\documentclass{amsart}
\usepackage{graphicx}
\usepackage{amscd}
\usepackage{amsmath}
\usepackage{amsfonts}
\usepackage{amssymb}
\theoremstyle{plain}
\newtheorem{theorem}{Theorem}[section]
\newtheorem{corollary}[theorem]{Corollary}
\newtheorem{lemma}[theorem]{Lemma}
\newtheorem{proposition}[theorem]{Proposition}
\theoremstyle{definition}
\newtheorem{example}[theorem]{Example}

\newtheorem{definition}[theorem]{Definition}

\newtheorem{remark}[theorem]{Remark}
\theoremstyle{remark}

\begin{document}
\title{Modprime and modprimary ideals}

\author{Tiberiu Dumitrescu}

\address{Facultatea de Matematica si Informatica,University of Bucharest,14 A\-ca\-de\-mi\-ei Str., Bucharest, RO 010014,Romania}
\email{tiberiu\_dumitrescu2003@yahoo.com}


\begin{abstract}\noindent
We abstract the concept of square-diﬀerence factor absorbing ideal of a commutative ring introduced by Anderson, Badawi and Coykendall.
\end{abstract}

\maketitle

\section{Introduction}

Let $R$ be  ring (throughout by "ring" we mean a  commutative unitary ring). According to \cite{ABC}, 
a nonzero proper ideal $I$ of $R$ is said to be {\em 
square-diﬀerence factor absorbing (sdfa)} if $x^2-y^2\in I$ (with $x,y\in R$) implies $x+y\in I$ or $x-y\in I$.
Changing  $x$ by $x+y$ we get equivalently: $(x+2y)x\in I$  implies $x+2y\in I$ or $x\in I$, that is, 
$xy\in I$ and $x\equiv_{2R} y$   implies $x\in I$ or $y\in I$. 
Put in this way,  sdfa condition appears as  a prime-like condition filtered by congruence $x\equiv_{2R}y$. We abstract this idea in  (\ref{1}) below.  
As usual, for $x,y\in R$ and $H$ an ideal of $R$, $x\equiv_H y$ ($x$ 
{\em congruent to} $y$ mod $H$) means $x-y\in H$. 
We introduce our two key concepts.
\begin{definition} \label{1}  
Let $H$ be an ideal  of  a ring $R$. A proper ideal  $I$ of $R$ is called:

$(i)$   {\em $H$-modprime}   if 
  $a,b\in R$, $ab\in I$    and  $a\equiv_H b$   implies $a\in I$ or $b\in I$,

$(ii)$ {\em $H$-modprimary}  if 
    $a,b\in R$, $ab\in I$    and  $a\equiv_H b$   
   implies $a\in I$ or $b\in \sqrt{I}$.
\end{definition}
So, for a  nonzero ideal, 
sdfa  $\Leftrightarrow$   $2R$-modprime.
For a proper ideal  of $R$ we  clearly have: 
$R$-modprime  $\Leftrightarrow$  prime $\Rightarrow$ $H$-modprime $\Rightarrow$  $H$-modprimary $\Leftarrow$ primary
$\Leftrightarrow$ $R$-modprimary.
For two integers $a,n\geq 2$, ideal $a\mathbb{Z}$ is $n\mathbb{Z}$-modprime iff $a$ is {\em $\tau_n$-prime} in the sense of  \cite[Section 5]{A1}.

In Section $2$, after proving  basic facts, we characterize the modprime and modprimary ideals  in (\ref{2}) and (\ref{20}) respectively (we refer to a result simply by its number).
In Section $3$, we describe the rings whose proper ideals are modprimary (see (\ref{58})). 
In Section $4$, as an invitation for further developments,  we introduce and briefly  illustrate another   "mod-concepts": mod-$n$-absorbing ideal of a ring  (\ref{87}-\ref{22})
and mod(prime/primary) element of a  multiplicative lattice (\ref{81}-\ref{120}). Our 
ring/lattice-theoretic terminology is standard like in \cite{Gi} and \cite{A} respectively.

\section{Modprime (modprimary) ideals}

We begin by  proving some basic facts.

\begin{proposition} \label{4}    
Let $I$,$H$,$K$ be ideals of a ring $R$, $I\neq R$  and 
let $\mathbf{p}$ be  "modprime" or "modprimary". 

$(i)$ $I$ is $H$-$\mathbf{p}$ iff
$I$ is $J$-$\mathbf{p}$ for any principal ideal $J\subseteq H$.

$(ii)$ If $I$ is $H$-$\mathbf{p}$  and   $K\subseteq H$, then  $I$ is 
$K$-$\mathbf{p}$. 

$(iii)$ Ideal $I$ is 
$H$-$\mathbf{p}$ iff $I$ is $K$-$\mathbf{p}$ for some ideal $H\subseteq K\subseteq H+I$.

$(iv)$   If $I$ is $H$-modprime, then $I$  is   radical. 

$(v)$ If $H\subseteq I=\sqrt{I}$, then $I$ is  $H$-modprime (called {\em trivial  modprime ideal}).

$(vi)$  If  $H\subseteq  \sqrt{I}$, then $I$ is $H$-modprimary
(called {\em trivial modprimary ideal}).

$(vii)$ If $I$ is $H$-modprimary, then $\sqrt{I}$ is $H$-modprime.

$(viii)$ If two $H$-modprimary ideals have the same radical, then their intersection is $H$-modprimary.

$(ix)$ If $H\not\subseteq Z(R/I)$  (i.e. $H$ contains a regular element mod $I$) and $I$ is $H$-modprime (resp. $H$-modprimary), then $I$ is prime (resp. primary).
\end{proposition}
\begin{proof}
Assertions $(i$-$ii)$  and $(viii)$ are clear.
$(iii)$ 
It suffices to prove implication $(\Rightarrow)$ for $K=H+I$. Let $a,b\in R$ with $ab\in I$ and $a\equiv_{I+H}b$. Then $a+i\equiv_H b$ for some $i\in I$. As $a+i\in I$ iff $a\in I$, we are done. 
$(iv)$ Use   definition for $a=b$.
\\
$(vi)$ 
If $ab\in I$, $a\equiv_Hb$ and $H\subseteq \sqrt{I}$, then $a^2\in \sqrt{I}$, so $\{a,b\}\subseteq \sqrt{I}$; $(v)$ follows similarly.
$(vii)$
If $ab\in \sqrt{I}$ and $a\equiv_Hb$, then $(ab)^n\in I$ for some $n$ and $a^n\equiv_Hb^n$, so $a$ or $b$ is in $\sqrt{I}$.
$(ix)$  
Suppose that $I$ is $H$-modprimary and pick $h\in H-Z(R/I)$. If $ab\in I$ with  $a,b\in R$, then $ha\in I$ or $(hb)^n\in I$ for some $n\geq 1$, so $a\in I:h=I$ or $b^n\in I:h^n=I$; thus $I$ is primary. The  modprime case follows similarly.
\end{proof}

Modprimeness and modprimality behave well under ring morphisms.

\begin{proposition} \label{4a}   
Let $f:R\rightarrow T$ be a ring morphism and let
$\mathbf{p}$ be  "modprime" or "modprimary".

$(i)$ If $I$ is an  $H$-$\mathbf{p}$ ideal of  $T$, then $f^{-1}(I)$ is an $f^{-1}(H)$-$\mathbf{p}$ ideal  of  $R$.
 
$(ii)$ If $f$ is surjective and $I$ is an $H$-$\mathbf{p}$
ideal  of  $R$ containing $ker(f)$, then 
 $IT$ is an $HT$-$\mathbf{p}$  ideal  of  $T$.
 
$(iii)$ Ideal $I$ is $H$-$\mathbf{p}$ iff $0$ is a
$(I+H)/I$-$\mathbf{p}$ ideal of $R/I$.

$(iv)$ Let $f$ be the fraction  canonical map $R\rightarrow R_S=T$ where $S\subseteq R$ be  a multiplicative set.
If  $I$ is an $H$-$\mathbf{p}$ ideal of $R$ disjoint of $S$, then  $IT$ is an $HT$-$\mathbf{p}$  ideal  of  $T$.

\end{proposition}
\begin{proof}
$(i)$ is easy.
$(ii)$ Set $K=ker(f)$. Let $a,b\in R$ with $f(a)f(b)\in IT$ and $f(a)\equiv_{HT} f(b)$. Then $ab\in I$ and 
$a\equiv_{H+K}b$. By   (\ref{4}.iii), $a\in I$ or $b\in I$.
$(iii)$ 
Apply $(i$-$ii)$ above and   (\ref{4}.iii).
$(iv)$ 
Let $a,b\in R$ with $f(a)f(b)\in IT$ and $f(a)\equiv_{HT} f(b)$. There exists some $s\in S$ such that 
$(sa)(sb)\in I$ and $sa\equiv_{H} sb$. We get $sa\in I$ or 
$sb\in I$, hence $f(a)\in IT$ or $f(b)\in IT$.
\end{proof}

\begin{proposition} \label{4b}  
Let  
$H_1\times H_2$ be an ideal of a direct product ring $R_1\times R_2$ and let
$\mathbf{p}$ be  "modprime" or "modprimary".
Up to a   coordinate swap, a non-trivial $H_1\times H_2$-$\mathbf{p}$ 
ideal of $R_1\times R_2$  has the form:  trivial $H_1$-modprime (or $R_1) \times$   $H_2$-$\mathbf{p}$ ideal.
\end{proposition}
\begin{proof}
$(\Leftarrow)$ 
Let $I_1$ be a trivial $H_1$-modprime (or $R_1$) and $I_2$ be a $H_2$-$\mathbf{p}$ ideal. Let $(a_1,a_2),(b_1,b_2)\in R_1\times R_2$ 
such that their product is in $I_1\times I_2$ and $a_j\equiv_{H_j} b_j$, $j=1,2$.
As $I_1$ is trivial modprime (or $R_1$), we get $\{a_1,b_1\}\subseteq I_1$, hence 
$I_1\times I_2$ is $H_1\times H_2$-$\mathbf{p}$ because  $I_2$ is $H_2$-$\mathbf{p}$.
$(\Rightarrow)$
Suppose $I_1\times I_2$ is $H_1\times H_2$-$\mathbf{p}$ and there exists  $h_2\in H_2-\sqrt{I_2}$. Clearly $I_2$ is $H_2$-$\mathbf{p}$.
Let $a \in R_1$ such that $a^2\in I_1$. From $(a,0)(a,h_2)\in I_1\times I_2$, we get $a\in I_1$; thus $I_1$ is radical. Let $h_1\in H_1$. From $(h_1,0)(0,h_2)\in I_1\times I_2$, we get $h_1\in I_1$.
So $I_1$ is  trivial $H_1$-modprime or $R_1$.
\end{proof}

Endowe the spectrum $X=Spec(R)$ of a 
ring $R$   with Zariski topology (i.e. the topology whose closed resp. open sets are  $V(I)=\{P\in X |\ P\supseteq I\}$ resp.  $D(I)=X-V(I)$ for $I\subseteq R$).
The next result characterizes the modprime ideals.

\begin{theorem}\label{2}  
Let $R$ be a ring, $I$ a  radical proper  nonprime ideal of $R$ and $H\not\subseteq I$ an ideal of $R$.
The following are equivalent.

$(i)$ ${I}$ is $H$-modprime.

$(ii)$ $({I}:H)$ is a prime ideal.

$(iii)$ $Min(I)\cap D(H)$ is a singleton.

$(iv)$ There exists $S\subseteq Spec(R)$ such that $\bigcap S= {I}$    and  $S\cap D(H)$ is a singleton.

$(v)$ $I=J\cap P$ where $J$ is a trivial $H$-modprime ideal and $P\in D(H)$. 

$(vi)$ $V(I)\cap D(H)$ is irreducible in its induced Zariski topology.

\end{theorem}
\begin{proof} 
Changing $R$ by $R/I$, we may assume that  $I=0$, $R$ is a reduced non-domain and $H\neq 0$ (use (\ref{4a}) and standard ring-theoretic facts).
$(i) \Rightarrow (ii)$ Let  $a,b\in R$ with $ab\in (0:H)$ and $a\notin (0:H)$; pick  $h_0\in H-(0:a)$. If $h\in H$, we have $(ah_0)(bh)=0$, so $bh=0$ 
because $0$ is $H$-modprime (and $ah_0, bh\in H$). So $b\in (0:H)$, hence $(0:H)$ is prime.
$(ii) \Rightarrow (iii)$
Note that $Min(0)\cap D(H)$ is nonempty, because  $R$ is reduced and $H\neq 0$. 
If  $P\in Min(0)\cap D(H)$, then $(0:H)\subseteq (P:H)=P$, so $P=(0:H)$ by $(ii)$. 
Thus $Min(0)\cap D(H)=\{(0:H)\}$.
$(iii) \Rightarrow (iv)$ We may take $S=Min(0)$.
$(iv) \Rightarrow (v)$ Let $J=\bigcap (S\cap V(H))$ and $P$ the unique element of $S\cap D(H)$. Then $J\cap P=\bigcap S =0$ and $H\subseteq J$. 
$(v) \Rightarrow (i)$
Let $a\in R$ and $h\in H$ such that $a(a+h)=0$. As 
$J$ is radical and contains $H$ we get $\{ a,a+h\}\subseteq J$. Since $J\cap P=0$ and $P$ is prime, we are done.
$(iv) \Rightarrow (vi)$
From  $\{P\}=Min(0)\cap D(H)$, we get $D(H)\subseteq V(P)$, so $D(H)$ is irreducible as an open subset of the irreducible space $V(P)$, cf. \cite[Ch. 0, 2.1.6]{Gr}.
$(vi) \Rightarrow (ii)$
Since $R$ is reduced, we get $\bigcap D(H)=(0:H)$.
As $D(H)$ is irreducible, its closure $V(0:H)$ is also irreducible (cf. \cite[Ch. 0, 2.1.7]{Gr}), so $(0:H)$ is a prime ideal.
\end{proof}

\begin{corollary} \label{40}  
Let $H$    be an  ideal  of a ring $R$. Any $H$-modprime ideal is prime, trivial $H$-modprime or 
a prime   intersected to a trivial $H$-modprime.
\end{corollary}
\begin{proof}
This is $(i) \Leftrightarrow (v)$ in  (\ref{2}).
\end{proof}

\begin{example}\label{3}  
Let $h\geq 2$. The nonzero $h\mathbb{Z}$-modprime ideals of $\mathbb{Z}$  are:
$m\mathbb{Z}$ where  $m\geq 2$ is a square-free factor of $h$, $p\mathbb{Z}$ with $p$   a prime nonfactor of $h$ or an intersection $m\mathbb{Z}\cap p\mathbb{Z}=mp\mathbb{Z}$, cf. (\ref{40}). 
This is \cite[Theorem 5.2]{A1}.
\end{example}


\begin{corollary} \label{31}  
Let  $H$  be an ideal of a ring $R$. 

$(i)$ Every proper radical  ideal of $R$ is $H$-modprime iff
 $D(H)$ is linearly ordered.

$(ii)$ Every proper ideal of $R$ is $H$-modprime iff
$R$ is von Neuman regular and either $H=0$ or $(0:H)$ is a maximal ideal.
\end{corollary} 
\begin{proof}
$(i)$ follows from  (\ref{2}).
$(ii)$ Combine $(i)$ with the following two facts: any modprime ideal is radical (\ref{4}); a ring is von Neumann regular iff its ideals are radical.
\end{proof}

\begin{proposition} \label{5}    
Let $I$, $J$ and $H$ be ideals of a ring $R$. If $I$ is  trivial $H$-modprime and $J$ is  $H$-modprimary, then $I\cap J$ is $H$-modprimary.
\end{proposition} 
\begin{proof} 
Let $a,b\in R$ such that $ab\in I\cap J$ and $a-b\in H$.  We get   
$a\in J$ or $b\in \sqrt{J}$,  while $\{a, b\}\subseteq I$, because $H\subseteq I=\sqrt{I}$. So $a\in I\cap J$ or $b\in \sqrt{I\cap J}$.
\end{proof}

\begin{example}   
The ideal $I=(x^2,y)\cap (z)$ of  $\mathbb{Q}[x,y,z]$
 is not $(y)$-modprimary because  $xz(xz+y)\in I$,  
$xz\notin I$, $xz+y\notin \sqrt{I}$.
By (\ref{5}), $I$ is  $(z)$-modprimary.
\end{example}

In (\ref{20}) we  classify the modprimary ideals. A lemma is in order.

\begin{lemma} \label{9}  
Let $H$, $J$ and $Q$ be ideals of a ring $R$ such that  
 $J\cap Q$ is  $H$-modprimary,
$H\subseteq \sqrt{J}$ and
$H\not\subseteq \sqrt{Q}$. 
Then $J\cap Q = \sqrt{J}\cap Q$. 
If, in addition, $J+Q=R$, then $J  = \sqrt{J}$. 
\end{lemma} 
\begin{proof} 
Suppose that $J\cap Q \neq \sqrt{J}\cap Q$, so there exits an element $a\in \sqrt{J}\cap Q- J$ such that $a^2\in J$.
As $\sqrt{H\cap J}=\sqrt{H}\not\subseteq \sqrt{Q}$, there exits an element $h\in H\cap J-\sqrt{Q}$; note that 
$a+h\notin \sqrt{Q}$.
Then  relations $a(a+h)\in J\cap Q$, $a\notin J$, $a+h\notin \sqrt{Q}$, contradict our assumption that  $J\cap Q$ is  $H$-modprimary. So $J\cap Q = \sqrt{J}\cap Q$. If $J+Q=R$, then
$J=(J\cap Q):Q = (\sqrt{J}\cap Q):Q=\sqrt{J}$.
\end{proof}

Recall that a proper ideal $I$ is   trivial $H$-modprimary   if $H\subseteq \sqrt{I}$, see (\ref{4}).

\begin{theorem} \label{20}  
Let $H$    be an  ideal  of a ring $R$. Any $H$-modprimary ideal of $R$ is
primary, trivial $H$-modprimary, or
a primary ideal intersected to a trivial $H$-modprime ideal.
\end{theorem} 
\begin{proof} 
Suppose that $I$ is $H$-modprimary but neither primary nor trivial $H$-mod\-primary.
By (\ref{4a}.iii)  we may assume that $I=0$.
Pick a non-nilpotent element $h\in H$. 
If $x\in H\cap (0:h)$, then  
 $xh=0$ and  $x\equiv_H xh\equiv_H 0$, so $x=0$ because $0$ is  $H$-modprimary; thus  $H\cap (0:h)=0$.
Since $h$ is non-nilpotent, 
$H\not\subseteq \sqrt{(0:h)} $. By (\ref{9}), we get $\sqrt{H}\cap (0:h)=0$ 
where   $\sqrt{H}$ is a trivial $H$-modprime ideal. 
In order to complete, it suffices to prove that $(0:h)$ is a primary ideal.
We have  $h(0:h^2) \subseteq H\cap (0:h)=0$, hence $(0:h)=(0:h^n)$ for each $n\geq 1$.
If $ab\in (0:h)$, then $(ha)(hb)=0$, hence $ha=0$ or $(hb)^n=0$ for some $n$ (since $0$ is $H$-modprimary), so $a\in (0:h)$ or $b^n\in (0:h^n)=(0:h)$. Thus $(0:h)$ is a primary ideal. 
\end{proof}

\begin{remark} \label{23}  
Note that the proof above shows that $I=\sqrt{H+I}\cap (I:h)$ with $(I:h)$ a primary ideal for each $h\in H-\sqrt{I}$. Moreover, let $I=J\cap Q$ with $J$ a trivial $H$-modprime ideal and $Q$ a $P$-primary ideal with $H\not\subseteq P$. If $h\in H-P$, then $(I:h)=(J:h)\cap (Q:h)=Q$.
\end{remark}

\begin{example}   
Let $h\geq 2$. The nonzero $h\mathbb{Z}$-modprimary ideals of $\mathbb{Z}$  are:
$m\mathbb{Z}$ where  $m\geq 2$ divides some power of $h$, $p^k\mathbb{Z}$ with $p$   a prime nonfactor of $h$   (and $k\geq 1$) or an intersection $r\mathbb{Z}\cap p^k\mathbb{Z}=rp^k\mathbb{Z}$
where  $r\geq 2$ is a square-free factor of $h$ and 
$p$   a prime nonfactor of $h$ (and $k\geq 1$), cf. (\ref{20}). 
\end{example}

\begin{corollary}  
Let $H,I$    be ideals  of a ring $R$ and 
let $\mathbf{p}$ be  "modprime" or "modprimary".
Then $I$ is $H$-$\mathbf{p}$ iff it is 
$\sqrt{H}$-$\mathbf{p}$.
\end{corollary} 
\begin{proof} 
Apply    (\ref{2}.v) and (\ref{20}).
\end{proof}

\begin{corollary}   
Let $H$    be an  ideal  of a ring $R$ and 
let $\mathbf{p}$ be  "modprime" or "modprimary".
If $I$ is an $H$-$\mathbf{p}$ ideal of $R$, then $IR[X]$ is an $HR[X]$-$\mathbf{p}$ ideal of $R[X]$.
\end{corollary} 
\begin{proof} 
It is well-known that if $I$ is a prime, primary or radical ideal of $R$ then so is $IR[X]$ respectively. Apply   (\ref{40}) and (\ref{20}).
\end{proof}

\section{When all ideals are modprimary}

Let $R$ be a ring and $H$ an ideal of $R$. 
We introduce some   ad-hoc terminology. Say that $R$ is {\em $H$-good} if its proper ideals are $H$-modprimary.
Also call the elements of $V(H)$ {\em white primes} and those of $D(H)$ {\em black primes}. The aim of this section  is to describe the good rings (see (\ref{58})). We beging by listing some easy examples of good rings.
Recall that a ring  is {\em primary} if its proper ideals are primary.

\begin{proposition}  \label{55}  
The following rings are $H$-good.

$(\alpha)$ A primary ring.

$(\beta)$  A ring $R$ with  $H$ consisting of nilpotent elements.

$(\gamma)$ A domain $R$  whose zero ideal is black
and all nonzero primes are white.

$(\delta)$ A direct product   $A\times B$, where $A$ is a $0$-good von Neumann regular ring and  $B$  a good ring.

$(\varepsilon)$ A ring $R$   with only one  black prime $P$ which is not maximal such that   every subideal of $P$ is radical.
\end{proposition}
\begin{proof}  
$(\alpha)$ is clear. In case $(\beta)$, all proper ideals are trivial $H$-modprimary (and all primes are white).
In $(\gamma)$, all nonzero ideals are trivial $H$-modprimary while the zero ideal is prime.
Case $(\delta)$ is covered by (\ref{4b}). The good von Neumann regular rings are described in (\ref{31}).
$(\varepsilon)$ 
Let $I$ be a proper ideal of $R$. If $I\not\subseteq P$, then 
$V(I)$ consists of white primes, so $I$ is trivial $H$-modprimary. Suppose that $I\subseteq P$. 
Note that every prime contains $H$ or $P$, so $\sqrt{H}\cap P=\sqrt{0}$.
By modularity we get 
$$\sqrt{I+H}\cap P=\sqrt{(I+H)\cap P}=\sqrt{(I+(H\cap P)}=\sqrt{I}=I$$ because   $I$ is radical. By (\ref{5}), $I$ is $H$-modprimary. Note that $(\gamma)$ is a particular case of $(\varepsilon)$.
\end{proof}

In this section, we shall refer to the list above by saying that a certain good ring is {\em of type 
$(x)$} with $x$ between $\alpha$ and  $\varepsilon$.
We shall prove that, up to isomorphism, every good ring is in this list.
The following lemma is well-known, but   we include a proof for reader's convenience.

\begin{lemma}  \label{51}   
A ring $R$ is  primary  iff it is a zero-dimensional local ring or a one-dimensional local domain.
\end{lemma}
\begin{proof}  
$(\Rightarrow)$ 
As an intersection of two distinct maximal ideals cannot be primary, $R$ is local (say) with maximal ideal  $M$.
 Suppose there exists a nonzero prime ideal $P\neq M$. Select $0\neq x\in P$ and $y\in M-P$. As $xyR$ is primary and $y\notin P$, we get $x\in xyR$, so $x(1-ry)=0$ for some $r\in R$. As $1-ry$ is a unit, we get $x=0$, a contradiction.
$(\Leftarrow)$ is a consequence of the fact that an ideal with maximal radical is primary.
\end{proof}

The following lemma is similar to (\ref{51}).

\begin{lemma}  \label{52}  
Let $R$ be an $H$-good ring and $P\subset M$ two primes with $P$   black. Then $PR_M=0$. 
\end{lemma}
\begin{proof}  
Localizing (cf. (\ref{4a})), we may suppose that $R$ is local with maximal element $M$.
If $H=R$, then $R$ is primary, so  (\ref{51}) applies.
Suppose that $H\neq R$ and $P$ is nonzero.  
Select $0\neq x\in P$, $h\in H-P$ and  set $y=x+h$. As $xyR$ is $H$-modprimary and $y\notin P$, we get $x\in xyR$, so $x(1-ry)=0$ for some $r\in R$. As $1-ry$ is a unit, we get $x=0$, a contradiction.
\end{proof}

Next we prove that a good ring has  at most two black primes. 

\begin{lemma}   \label{53}  
If $R$ is an $H$-good ring, then  $D(H)$ is a singleton or a chain $P\subset N$ of two (black) primes; in the second case $N$ is maximal.
\end{lemma}
\begin{proof}  
Deny, so suppose that  we may find  three black primes $P_i$, $i=1,3$ or  two  incomparable black primes $P_1,P_2$. In either case, there exists an element $h\in H$ outside those $P_i$'s. As $R_h$ is a primary ring  (cf. (\ref{4a})),  we get a contradiction, cf.    (\ref{51}).
In the second case we still have to prove that $N$ is maximal. Deny, so there exists a white maximal ideal $M\supset N$. By (\ref{52}), we get $NR_M=PR_M=0$, thus contradicting the strict inclusion $P\subset N$.
\end{proof}

\begin{lemma}   \label{54}  
Let $R$ be  an $H$-good ring  which has a  maximal black prime. Then each ideal  $I$  of $R$ with $H\subseteq \sqrt{I}$ is radical.
In particular, $R/H$ is a von Neumann regular ring.
\end{lemma}
\begin{proof}  
Let $N$ be the unique maximal black prime, cf. (\ref{53}).
Let $I$ be an ideal whose radical contains $H$.
Note that the radical of $I\cap N$ is not prime, so $I\cap N$ is 
$H$-modprimary (as $R$  is $H$-good) but not primary.
Since  $I+N=R$, we get $I=\sqrt{I}$, cf. (\ref{9}).
\end{proof}


\begin{proposition}   
If $R$ is an $H$-good ring  which has a  maximal black prime,
then $R$ is of type $(\alpha)$ or $(\delta)$.
\end{proposition}
\begin{proof}
We may suppose that $R$ has white primes, otherwise we have $H=R$, so $R$ is of type $(\alpha)$.
By (\ref{53}), we have two cases. 

{\em Case (1):} $R$  has only one   black prime $N$ which is  maximal.  Note that $N$ is also minimal and  $H+N=R$.
As $R$ has at least one minimal prime besides $N$,
the zero ideal is not primary.
By (\ref{23}) and (\ref{54}), we have  $0=\sqrt{H}\cap Q$ where $Q$ is an $N$-primary ideal. 
By Chinese Reminder Theorem, $R$ is isomorphic to $R/{H}\times R/Q$, 
where $R/Q$ is zero-dimensional local, $R/H$ is von Neumann regular (cf.  (\ref{54})) and the image of $H$ in $R/{H}\times R/Q$ is $0\times R/Q$.
So $R$ is of type ($\delta$).

{\em Case (2):}  $R$   has two  black primes $P\subset N$; by (\ref{53}), $N$ is maximal. 
{\em We claim that $V(P)=\{P,N\}$.}
By contrary, suppose there exists a white prime $M\supseteq P$. Pick $x\in M-N$ and set $y=x^2$. As $y$ avoids the black primes, we get $H\subseteq \sqrt{yR}$. Note that 
${yR}\cap N$ is neither primary (its radical is not prime) nor trivial $H$-modprimary; besides $yR+N=R$.
By (\ref{9}),  we get  $yR=\sqrt{yR}$. 
It follows that  $xR=x^2R$, thus $x(1-rx)=0\in P$ for some $r\in R$.  As $x\notin P$, we get $\{1-rx,x\}\subseteq M$, a contradiction. {\em Thus $V(P)=\{P,N\}$}. It follows that $P+H=R$.
As $R$ has at least one (white) minimal 
prime besides $P$, the zero ideal is not primary.
By  (\ref{23}), we get $0=\sqrt{H}\cap Q$ where $Q$ is a $P$-primary ideal. By (\ref{54}), $H$ is radical; also $Q=P$ because $PR_N=QR_N=0$, cf. (\ref{52}).
Hence $0={H}\cap P$.
The Chinese Reminder Theorem  shows that $R$ is isomorphic to $R/H\times R/P$,
where $R/P$ is a one-dimensional local domain, $R/H$ is von Neumann regular  (cf.  (\ref{54})) and the image of $H$ in $R/{H}\times R/P$ is $0\times R/P$.
So $R$ is of type ($\delta$).
\end{proof}

\begin{proposition} \label{57}  
Let $R$ be an $H$-good ring  which has only one  black prime $P$ which is not maximal. Then $R$ is of type $(\varepsilon)$. If, in addition, 
$Max(R)-V(P)$ is empty (resp. finite), then 
 $R$ is of type ($\gamma$) (resp. ($\delta$)).
\end{proposition}
\begin{proof}
Let $Q$ be a $P$-primary ideal and $M$ a (white) maximal ideal containing $P$. By (\ref{53}) we have  $QR_M=PR_M=0$, so $Q=R\cap QR_M=R\cap PR_M=P$; that is,  $P$ is the only $P$-primary ideal.
Let $I\subset P$ be an ideal of $R$.    Then $I$ is neither primary (as there exist minimal white primes) nor trivial $H$-modprimary.
By (\ref{23}), we have $I=\sqrt{I+H}\cap P$, so $I$ is radical. 
Thus $R$ is of type $(\varepsilon)$.

For  "in addition" part, suppose first that $Max(R)-V(P)$ is empty, that is, $P$ is contained in the Jacobson radical.
By (\ref{53}), $PR_M=0$ for each  $M\in Max(R)$, so $P=0$.
Thus $R$ is of type ($\gamma$). 
Suppose now that $Max(R)-V(P)$ is finite. Then $Max(F)\cap V(F)\subseteq V(P)$ for some finitely generated subideal $F$ of $P$. As $PR_M=0$ for each maximal ideal $M\supseteq P$ (cf.  (\ref{53})), we get $PR_M=FR_M$ for $M\in Max(R)$, so $P=F$. 
Invoking (\ref{53}) again, we can  check locally that $P=P^2$.
So $P$ is generated by some idempotent element $e$; set $f=1-e$.
Hence $R$ is isomorphic to $eR\times fR$, where $fR$ is a type $(\gamma)$ domain isomorphic to $R/P$. Applying (\ref{4b}), for ideals of type $J\times 0$ (with $J$ ideal of $eR$) we see that $J$ is radical, so $eR$ is a good von Neumann regular ring. So $R$ is of type 
($\delta$).
\end{proof}

\begin{remark}  \label{58}  
The work done in this section shows that, up to isomorphism,  all good rings  are listed in (\ref{55}). 
\end{remark}

\section{Two extensions}

In this section, as an invitation for further developments,  we introduce and briefly  illustrate another  three "mod-concepts".
We begin with:

\begin{definition} \label{87}  
Let $H$ be an ideal of  a ring $R$ and $n\geq 1$. A proper ideal $I$ of $R$ is said to be {\em $H$-mod-$n$-absorbing}  if 
$a_1\cdots a_{n+1}\in I$ with 
$a_1,..., a_{n+1}$ $H$-congruent elements of $R$ implies that some $n$-factor subproduct of $a_1\cdots a_{n+1}$ is in $I$. 
\end{definition}

Next, we characterize  the mod-$n$-absorbing  ideals of  $\mathbb{Z}$.  Say that an integer $x\geq 2$ has  {\em length} $k$ if $x$ is a product of $k$ primes (e.g. $12$ has length $3$).

\begin{proposition} \label{83}   
Let    $n,h,x \geq 2$  be integers and let
$C$ be  the set of all  common  prime divisors of pair 
$(x,h)$; set  $y:=x/\prod_{p\in C}p^{v_p(x)}$.\\
 Then $x\mathbb{Z}$ is $h\mathbb{Z}$-$n$-mod-absorbing iff $y$ has length $\leq n$ and,
 for each $p\in C$, the following three conditions hold:

$(1)$ $n+1$ does not divide $v_p(x)$,

$(2)$ $v_p(x)   \leq  (n+1)v_p(h)$,

$(3)$ $v_p(x)/n  \leq 1+[v_p(x)/(n+1)]$.
\\ Here $v_p$ is   the $p$-adic valuation
and $[.]$ is the floor function.
\end{proposition} 
\begin{proof} 
$(\Rightarrow)$. 
Suppose, by contrary,  that $y=a_1\cdots a_{n+1}$ with  $a_i>1$ for all $i$; set $z=h(x/y)$. The factors  of the product $t=(za_1)\cdots (za_{n+1})$  are  divisible by $h$,  $t$ is divisible by $x$ and no $n$-subproduct of $t$ is divisible by $x$, thus contradicting our hypothesis.
Indeed, if say $x$ divides $(za_1)\cdots (za_{n})$,   we get the contradiction that  $y$ divides $a_1\cdots a_{n}$ (since $y$ is prime to $z$). 
So $y$ has length $\leq n$.
Suppose that  $m:=v_p(x)/(n+1)$ is integer for some $p\in C$. 
Set $u=p^m(x/p^{v_p(x)})$. Then 
$x$ divides $u^{n+1}$ but not $u^{n}$ (because $v_p(u^n)<v_p(x)$), thus contradicting our hypothesis. So condition $(1)$ holds.
Suppose that $v_p(h) \leq c:= [ v_p(x)/(n+1)]$ for some $p\in C$. 
Set $w= (x/p^{v_p(x)})(h/p^{v_p(h)})$. There exists a product $q$ with $n+1$ factors  chosen from the set $\{p^cw,p^{c+1}w\}\subseteq h\mathbb{Z}$ with $v_p(q)=v_p(x)$. Then $q$ is  divisible by $x$, but any $n$-subproduct $q'$ of $q$ is not divisible by $x$ (because $v_p(q')<v_p(x)$), thus contradicting our hypothesis. So condition $(2)$ holds.
In order to prove $(3)$, pick $p\in C$ then set $c= [v_p(x)/(n+1)]$ and
$z=x/p^{v_p(x)}$. Note that $(n+1)(c+1)\geq v_p(x)$, 
so $x$ divides $(p^{c+1}z)^{n+1}$, hence 
$x$ divides $(p^{c+1}z)^{n}$ by our hypothesis. We get  $n(c+1)=v_p((p^{c+1}z)^{n})\geq v_p(x)$, hence $v_p(x)/n-c\leq 1$, thus condition $(3)$ holds.

$(\Leftarrow)$. Suppose that $x$ divides $a_1\cdots a_{n+1}$ where the factors $a_i>1$ are congruent mod $h$.
We have to show that $x$ divides some $n$-subproduct of $a_1\cdots a_{n+1}$.
Pick $p\in C$ and set $c= [v_p(x)/(n+1)]$. By $(1)$, $v_p(a_j)\geq c+1$ for some index $j$. Since the $a_i$'s are congruent  mod $h$ and $v_p(h)\geq c+1$ (cf. $(2)$), we get $v_p(a_i)\geq c+1$ for every $i$, so $v_p(b)\geq (c+1)n\geq v_p(x)$ (cf. $(3)$) for each $n$-subproduct $b$ of $a_1\cdots a_{n+1}$. Thus $x/y$ divides each $n$-subproduct of $a_1\cdots a_{n+1}$. As $y$ and $x/y$ are coprime and $y$ has length $\leq n$, we are done.
\end{proof}

\begin{remark}  
$(i)$ For a given $n\geq 2$, it can be seen that the positive integers $m$ satisfying condition $m/n-[m/(n+1)]\leq 1$ (i.e. condition $(3)$ in   (\ref{83})) are the $n(n+1)/2$ numbers $\{a(n+1)+b\ |\  0\leq a\leq n-1, \ 1\leq b\leq n-a\}$.
$(ii)$ Condition $(2)$ in   (\ref{83}) means $x/y$ divides $h^{n+1}$.
$(iii)$ We give five examples for (\ref{83}) with $n=2$. The first one is $240\mathbb{Z}$ as $28\mathbb{Z}$-$2$-mod-absorbing ideal, the other four  are in the form
$(x,h,$ counterexample, reason$)$:

$(720,28, 12\cdot 12\cdot 40$; $y$ has length $3$),

$(120,28, 30\cdot 30\cdot 30$; condition $(1)$ fails),

$(240,14, 6\cdot 6\cdot 20$; condition $(2)$ fails),

$(480,28, 12\cdot 12\cdot 460$; condition $(3)$ fails).
\end{remark}

As an extension of (\ref{2}), we   characterize the radical mod-$n$-absorbing ideals.

\begin{theorem}\label{22}  
Let $R$ be a ring, $I$ a proper radical ideal of $R$, $H$ an ideal not contained in $I$ and $n\geq 2$
The following are equivalent.

$(i)$ ${I}$ is $H$-mod-$n$-absorbing.

$(ii)$ $({I}:H)$ is $n$-absorbing.

$(iii)$ $|Min(I)\cap D(H)|\leq n$.

$(iv)$ There exists $S\subseteq Spec(R)$ such that $\cap S={I}$    and  $|S\cap D(H)|\leq n$.

$(v)$ $I=J\cap K$ with $J$  a trivial $H$-modprime ideal 
and $K$ an $n$-absorbing ideal.

$(vi)$ $V(I)\cap D(H)$ with induced Zariski topology has at most $n$ irreducible components.
\end{theorem}
\begin{proof} 

{$(i) \Rightarrow (iii)$}
Suppose there exist $n+1$ distinct prime ideals $P_1$,.., $P_{n+1}$ in $Min(I)\cap D(H)$. 
Pick $h\in H-\bigcup_{i=1}^{n+1} P_i$.
Choose   elements $x_i$, $ 1\leq i\leq n+1$ such that $x_i\in P_j$ iff $i=j$.  Changing $x_i$ by $x_ih$, we may assume $x_i\in H$ for each $i$. Since the $P_i$'s are minimal, 
we may also assume that any $x_i$  is sent to $IR_{P_i}$  in $R_{P_i}$.  
Choose   elements $c_i\in R-P_i$ such that 
$c_ix_i\in I$, $ 1\leq i\leq n+1$  and set $c=c_1+...+c_{n+1}$.
Then $(cx_1)x_2\cdots x_{n+1}\in I$ but all $n$-factor 
subproducts of $(cx_1)x_2\cdots x_{n+1}$ are not in $I$. Indeed, removing $(cx_1)$ we get $x_2\cdots x_{n+1}$ which is outside $P_1$, while removing some $x_i$ with $i\geq 2$, say $x_{n+1}$, we get $cx_1\cdots x_{n}=c_{n+1}x_1\cdots x_{n}$ which is outside $ P_{n+1}$. It follows that $I$ is not $H$-mod-$n$-absorbing, a contradiction.
{$(iii) \Rightarrow (iv)$} 
Take $S=Min(I)$.
{$(iv) \Rightarrow (v)$} 
Take $J=\bigcap (S\cap V(H))$ which is a trivial $H$-modprime ideal and $K=\bigcap (S\cap D(H))$  which is an intersection of at most $n$ prime ideals, hence an $n$-absorbing ideal.
{$(v) \Rightarrow (i)$}
Let $a_1\cdots a_{n+1}\in I$ with all $a_i$'s congruent mod $H$. As $J$ is a trivial $H$-modprime ideal, 
all $a_i$'s are in $J$. Since $K$ is $n$-absorbing, some $n$-factor subproduct of $a_1\cdots a_{n+1}$, say $a_1\cdots a_n$, belongs to $K$; thus $a_1\cdots a_n\in I.$
$(iii) \Rightarrow (ii)$
The ideal $(I:H)=\bigcap (Min(I)\cap D(H))$ is an intersection of at most $n$ prime ideals hence  it is $n$-absorbing.
$(ii) \Rightarrow (v)$ 
Take $J=\bigcap (Min(I)\cap V(H))$ and $K=(I:H)=\bigcap (Min(I)\cap D(H))$.
$(iii) \Rightarrow (vi)$
Let $Min(I)\cap D(H)=\{P_1,...,P_k\}$ with $k\leq n$. Then $(I:H)=P_1\cap\cdots \cap P_k$, so 
$Min(I:H)=\{P_1,...,P_k\}$, hence $V(P_1)$,...,$V(P_k)$ are the irreducible components of $V(I:H)$, thus $V(P_1)\cap D(H)$,...,$V(P_k)\cap D(H)$ are the irreducible components of $D(H)\cap V(I)$, (cf. \cite[Ch. 0, 2.1.6]{Gr}), because $D(H)$ is open in $V(I:H)$.
$(vi) \Rightarrow (iii)$
The closure of $V(I)\cap D(H)$ is $V(I:H)$, because 
$\bigcap  D(H) = (I:H)$. Since the number of irreducible components of $V(I)\cap D(H)$ is  at most $n$, it follows that $V(I:H)$ has the same property 
(cf. \cite[Ch. 0, 2.1.7]{Gr}), so $|Min(I:H)|\leq n$. As $Min(I)\cap D(H)\subseteq Min(I:H)$, we are done.
\end{proof}

Next, we introduce and briefly  illustrate the notions 
of   {\em mod(prime/primary) element} in a multiplicative lattice. Recall that a {\em  multiplicative  lattice} is a complete lattice  $(L,\leq)$ (with join $\bigvee$, meet $ \bigwedge$ and bottom element $0$) which is also  a commutative monoid with identity $1$ (the top element) such that
 $a( \bigvee_\alpha b_\alpha) = \bigvee_\alpha (ab_\alpha)  \mbox{ \ for all } a,b_\alpha\in L.$
For  $a,b\in L$,   $(a : b):=\bigvee \{c \in L\ | \ bc \leq a\}$. An element $c\in L$ is {\em compact} if   $c\leq \bigvee S$ with ($S\subseteq L$)  implies $c\leq \bigvee T$ for some finite subset $T\subseteq S.$ An element $x\in L$ is {\em proper} if $x\neq 1$.
Next, $L$ is a {\em $C$-lattice} if $1$ is compact, 
every element is a join of compact elements and every  product of two compacts is compact.
$L$ is {\em modular} if  
$(a\vee b)\wedge c = a\vee (b\wedge c)$ 
for all $a,b,c\in L$ with $a\leq c$.
For other basic definitions and facts concerning multiplicative lattices (e.g. compact, prime, primary, maximal or radical element) the reader may consult 
\cite{A, AJ, AJ1, D, JJ}.
{\em In the sequel by "lattice" we mean a modular $C$-lattice.}
We introduce our concepts:

\begin{definition}\label{81}   
Let $L$ be a lattice and $h\in L$. 
A proper element  $x\in L$ is called: 

$(i)$   {\em $h$-modprime} 
if $a,b\in L$,
$ab\leq x$ and  $a\vee h=b\vee h$ implies
$a\leq x$ or $b\leq x$,

$(ii)$    {\em $h$-modprimary}  
if $a,b\in L$,
$ab\leq x$ and  $a\vee h=b\vee h$ implies
$a\leq x$ or $b\leq \sqrt{x}$. 

\end{definition}
\noindent
These concepts are compatible with their "twins" in (\ref{1}), as  our next result shows.

\begin{proposition} \label{90}  
Let $L(R)$ be the lattice ideal of a ring $R$ and $I,H\in L(R)$, $I\neq R$. Also let $\mathbf{p}$ be  "modprime" or "modprimary".
Then 
$I$ is an $H$-$\mathbf{p}$  ideal (in the sense of (\ref{1})) iff $I$ is an $H$-$\mathbf{p}$ element of $L(R)$ (in the sense of (\ref{81})).
\end{proposition}
\begin{proof}
Direction  $(\Leftarrow)$  is clear because    
any two $H$-congruent elements $a,b$ of 
$R$ satisfy  $aR+H=bR+H$.
$(\Rightarrow)$ 
Suppose that $I$ is an $H$-modprime ideal.
Let $A,B\in L(R)$ such that $AB\subseteq I$ and $A+H=B+H$. By (\ref{2}.v),  $I=J\cap P$ where $J$ is a trivial $H$-modprime ideal (or $J=R$) and $P\in D(H)$ (or $P=R$). We have $A^2\subseteq (A+H)(B+H)\subseteq J$, so $A+B\subseteq \sqrt{J}=J$. Since $I=J\cap P$ and $P$ is prime (or $P=R$), we are done. The modprimary case follows similarly invoking (\ref{20}) instead of (\ref{2}).
\end{proof}

\begin{lemma} \label{104} 
Let $h$ and $x\neq 1$ be elements of a lattice $L$.

$(i)$   If $x$ is $h$-modprime, then $x$  is   radical. 

$(ii)$ If $h\leq x=\sqrt{x}$, then 
$x$ is  $h$-modprime (called {\em trivial  modprime element}).

$(iii)$  If  $h\leq \sqrt{x}$, then $x$ is $h$-modprimary
(called {\em trivial modprimary ideal}).

\end{lemma}
\begin{proof}
$(i)$ If $c\in L$ is a compact with $c^2\leq x$, then $c\leq x$. 
$(ii)$ If $a,b\in L$, $ab\leq x$ and $a\vee h=b\vee h$, then $a^2\vee b^2\leq (a\vee h)(b\vee h)\leq x$, so $a\vee b\leq x$.
$(iii)$ Deny. There exists $a,b\in L$ with $ab\leq x$, $a\vee h=b\vee h$, $a\not\leq x$, $b\not\leq \sqrt{x}$. Then $b^2\leq (a\vee h)(b\vee h)\leq \sqrt{x}$, so $b\leq \sqrt{x}$, a contradiction. 
\end{proof}

As an illustration, we give lattice versions of (\ref{2}) and (\ref{20})

\begin{theorem}  \label{91} 
Let $L$ be a C-lattice and $x,h\in L$ such that $x$ is not prime and $h\not\leq x=\sqrt{x}<1$.
The following are equivalent.

$(i)$ $x$ is $h$-modprime.

$(ii)$ $(x:h)$ is a prime element.

$(iii)$ $Min(x)\cap D(h)$ is a singleton.

$(iv)$ There exists $S\subseteq Spec(L)$ such that 
$\bigwedge S= x$    and  $S\cap D(H)$ is a singleton.

$(v)$ $x=j\wedge p$ where $j$ is a trivial $h$-modprime element and $p\in D(h)$. 

$(vi)$ $V(x)\cap D(h)$ is irreducible in its induced Zariski topology.

\end{theorem}
\begin{proof} 

$(i) \Rightarrow (ii)$
 Let  $a,b\in L$ with $ab\leq (x:h)$. 
Then $(ah)(bh)\leq x$, so 
$a\leq(x:h)$ or $b\leq (x:h)$
because $x$ is $h$-modprime.
$(ii) \Rightarrow (iii)$
As $h\not\leq x$, $Min(x)\cap D(h)$ is nonempty.
If  $p\in Min(x)\cap D(h)$, then $(x:h)\leq (p:h)=p$, so $p=(x:h)$ by $(ii)$; thus $Min(x)\cap D(h)=\{(x:h)\}$.
$(iii) \Rightarrow (iv)$ 
We may take $S=Min(x)$.
$(iv) \Rightarrow (v)$ 
Let $j=\bigwedge (S\cap V(h))$ and $p$ the unique element of $S\cap D(h)$. Then $j\wedge p=\bigwedge S =x$ and $h\leq j$.
$(v) \Rightarrow (i)$
Let $a,b\in L$ such that  $a\vee h=b\vee h$ and $ab\leq x$. By the proof of (\ref{104}.ii), we get 
$a\vee b\leq  j$. As $x=j\wedge p$ and $p$ is prime, we are done.
$(iii) \Rightarrow (vi)$
From  $\{p\}=Min(x)\cap D(h)$, we get $D(h)\subseteq V(p)$, so $D(h)$ is irreducible as an open set of the irreducible space $V(p)$, cf. \cite[Ch. 0, 2.1.6]{Gr}.
$(vi) \Rightarrow (ii)$
We get $(x:h)= \bigwedge V(x):h= \bigwedge (V(x)\cap D(h))$.
As $V(x)\cap D(h)$ is irreducible, its closure $V(x:h)$ is also irreducible (cf. \cite[Ch. 0, 2.1.7]{Gr}), so $(x:h)$ is a prime element.
\end{proof}

\begin{lemma} \label{109}  
Let $h$, $j$ and $q$ be elements of a lattice $L$ such that   $j\wedge q$ is  a $h$-modprimary element,
$h\leq \sqrt{j}$ and $h\not\leq \sqrt{q}$. 
Then $j\wedge q = \sqrt{j}\wedge q$. 
\end{lemma} 
\begin{proof} 
Suppose that $j\wedge q \neq \sqrt{j}\wedge q$; so there exits a compact element $a\leq \sqrt{j}\wedge q $ such that $a\not\leq j$ and $a^2\leq j$.
As $\sqrt{h\wedge j}=\sqrt{h}$, 
we get $h\wedge j \not\leq \sqrt{q}$.
We have  $a(a\vee (h\wedge j))\leq j\wedge q$, 
$a\not\leq j$, $ h\wedge j\not\leq\sqrt{q}$, which 
contradicts our assumption that  $j\wedge q$ is  $h$-modprimary. So $j\wedge q = \sqrt{j}\wedge q$.
\end{proof}

We give a lattice version of  (\ref{20}).

\begin{theorem} \label{120}  
If $L$ is a lattice and $h\in L$, then  every $h$-modprimary element of $L$ is
primary, trivial $h$-modprimary, or a meet 
of a primary element and a trivial $h$-modprime element.
\end{theorem} 
\begin{proof} 
Suppose that $x$ is a $h$-modprimary element which is  neither primary nor trivial $h$-modprimary.
Pick a compact $c\leq h$ with  $c\not\leq \sqrt{x}$.
{\em We claim that } $x=(x\vee h)\wedge (x:c)$.
Indeed, by modularity 
$(x\vee h)\wedge (x:c)=x\vee (h\wedge (x:c))$. 
Since $(h\wedge (x:c))c\leq x$, $c\not\leq \sqrt{x}$ and $x$ is  $h$-modprimary, we get $h\wedge (x:c)\leq x$, so the claim above holds. Since
$c\not\leq \sqrt{x}$ and $c$ is compact, we get 
$c\not\leq \sqrt{(x:c)}$, so $h\not\leq \sqrt{(x:c)}$.
By (\ref{109}), we get $x=\sqrt{x\vee h}\wedge (x:c)$.
To complete, it suffices to show that $(x:c)$ is a primary element, cf. (\ref{104}).
Note that $c(x:c^2)\leq h\wedge (x:c)\leq x$, so 
$(x:c^2)\leq (x:c)$, thus $(x:c)=(x:c^n)$ for each $n\geq 2$. Let $a,b\in L$ two compacts such that $ab\leq(x:c)$. Then $(ca)(cb)\leq x$, so $ca\leq x$ or $(cb)^n\leq x$ for some $n\geq 1$ (as $x$ is $h$-modprimary), so $a\leq (x:c)$ or $b^n\leq (x:c^n)=(x:c)$. Thus $(x:c)$ is a primary element.
\end{proof}

\begin{example} 
Consider the lattice whose underlying ordered set is given by 
$0<2<3<5<1$, $0<2<4<5<1$  with multiplication  
$2x=0$ for each $x<1$, $3^2=3$, $3\cdot 4=0$, $3\cdot 5=3$, $4^2=4$, 
$4\cdot 5=4$, $5^2=5$. A direct check shows that $3,4,5$ are prime, $2$ is $3$-modprime and $0$ is trivial $2$-modprimary. 
\end{example}

\end{document}